\documentclass[10pt]{amsart}

\usepackage[margin=1in]{geometry}
\usepackage[T1]{fontenc}
\usepackage{lmodern}
\usepackage{microtype}
\usepackage{bm}
\usepackage{amsmath,amssymb,amsthm,mathtools, xcolor}
\usepackage{hyperref}

\newtheorem{theorem}{Theorem}[section]
\newtheorem{proposition}[theorem]{Proposition}
\newtheorem{lemma}[theorem]{Lemma}
\newtheorem{corollary}[theorem]{Corollary}
\theoremstyle{remark}
\newtheorem{remark}[theorem]{Remark}

\newcommand{\E}{\mathbb E}
\newcommand{\N}{\mathbb N}
\newcommand{\Pp}{\mathbb P}
\newcommand{\R}{\mathbb R}
\newcommand{\TV}{\mathrm{TV}}
\newcommand{\GL}{\mathrm{GL}}
\newcommand{\Dir}{\texttt{Dirichlet}}
\newcommand{\Cat}{\texttt{Categorical}}
\newcommand{\Var}{\operatorname{Var}}
\newcommand{\1}{\mathbf 1}
\DeclareMathOperator{\Beta}{Beta}
\newcommand{\diam}{\mathrm{diam}}
\newcommand{\BE}{\mathrm{BE}}
\newcommand{\Comp}{\mathrm{Comp}}

\title[Gaussian limit profiles for cut-and-paste processes]{Gaussian limit profiles for cut-and-paste processes}
\author{Ivan Z. Feng}
\address{Department of Mathematics, University of Southern California, Los Angeles, CA, 90089, USA}
\email{ifeng@usc.edu}
\author{J. E. Paguyo}
\address{Department of Mathematics \& Statistics, McMaster University, Hamilton, ON, L8S 4K1, Canada}
\email{paguyoj@mcmaster.ca}
\date{\today}

\begin{document}

\begin{abstract}
We consider the mixing time of the cut-and-paste process. Under a mild hypothesis, we prove that the total variation limit profile is Gaussian, with a $\sqrt{\log n}$ cutoff window. This extends the results of Crane and Lalley, which established the cutoff phenomenon for this process. As an application, we show that the twisted Bose--Einstein Markov chain on $[k]^n$ has the same total-variation Gaussian limit profile and cutoff window. This generalizes the recent limit profile result of Nestoridi and Sly in the $k=2$ case. For the non-twisted Bose--Einstein Markov chain, this also resolves the total-variation part of Diaconis, Lin, and Ram's cutoff conjecture.
\end{abstract}

\maketitle

\section{Introduction} \label{sec:statement}

Fix an integer $k \geq 1$
and let $[k] := \{1, 2, \ldots, k\}$. We refer to the elements of $[k]$ as {\em colors}. A discrete-time, time-homogeneous Markov chain $(X_t)_{t \geq 0}$ on the space $[k]^\N$ of {\em $k$-colorings} of the natural numbers $\N := \{1, 2, \ldots\}$ is {\em exchangeable} if its transition kernel $K$ satisfies $K(\tau x,\tau A)=K(x,A)$ for every coloring $x$, measurable set $A$, and finite permutation $\tau$ of the coordinates.

If $(X_t)$ is exchangeable and Feller (with respect to the product topology on $[k]^\N$), Crane \cite[Proposition~2.2 and Theorem~1.1]{Crane} showed that $(X_t)$ admits a {\em paintbox representation}: there exists a unique probability measure $\Sigma$ on the space of $k \times k$ row-stochastic matrices 
and a sequence $\{S_t\}_{t \geq 1}$ of independent and identically distributed (iid) random matrices (called the {\em paintbox sequence}) drawn from $\Sigma$ such that, conditional on the entire sequence $\{S_t\}_{t \geq 1}$ and on $X_0, X_1, \ldots, X_m$, the coordinate random variables $\{X_{m+1}^i\}_{i \in \N}$ are independent, and $X_{m+1}^i$ has the categorical distribution specified by the $X_m^i$-th row of $S_{m+1}$. 
Here, $X_m^i$ denotes the $i$th coordinate of $X_m$. It follows that for any integer $n \geq 1$, the restriction $X_t^{[n]}$ of $X_t$ to the space $[k]^n$ of $k$-colorings of $[n]$ is also a Markov chain. Following Crane--Lalley \cite[Section~1]{CraneLalley}, we call $(X_t)$ and $(X_t^{[n]})$ {\em exchangeable Feller cut-and-paste chains} ({\em EFCP chains}). 

The construction of an {\em EFCP chain on $[k]^n$ with matrix law $\Sigma$} uses two sources of randomness. First draw the shared iid matrices $S_1,S_2,\ldots$ from $\Sigma$, independently of $X_0$. We use Crane's row-stochastic convention from \cite{Crane}, so that Crane--Lalley's one-step matrices \cite{CraneLalley} correspond to our $S_j^{\mathsf T}$. For $m\in\N$, let 
\begin{align*}
R_m:=S_1\dotsb S_m\qquad \text{and} \qquad Q_m:=R_m^{\mathsf T}=S_m^{\mathsf T}\dotsb S_1^{\mathsf T},
\end{align*}
so that $Q_m$ is a column-stochastic matrix.
Given $X_0,S_1,S_2,\ldots$, run the $n$ coordinate chains independently, each using $S_j$ at step $j$. Thus, for all $m\ge1$,
\begin{align} \label{conditionalproductformula}
\Pp(X_m^{[n]}=y\mid X_0,S_1,S_2,\ldots)=(R_m^{\otimes n})_{X_0^{[n]},y}=\prod_{i=1}^n(R_m)_{X_0^i,y_i},\qquad y\in[k]^n.
\end{align}
Here $R_m^{\otimes n}$ is the $n$-fold tensor product indexed by pairs of words in $[k]^n$. Running countably many such coordinate chains gives the process on $[k]^\N$ with these finite restrictions.

For the remainder of the paper, let $k\ge2$. Let $\Delta_k=\{p\in[0,1]^k:\sum_b p_b=1\}$ be the probability simplex. For $p\in\Delta_k$, write $\Cat(p)\{b\}=p_b$ for its categorical law on $[k]$. Crane and Lalley \cite[Theorem~5.7]{CraneLalley} related the mixing times on $[k]^n$ to contraction of the products $Q_m$. On $\Delta_k$ we use Lebesgue measure on its affine span, and on $\Delta_k^k$ the corresponding product measure. Define Hypothesis (\ref{eq:density}) to be
\begin{equation*}
S_1 \text{ has a joint density }f\in L^p(\Delta_k^{k}) \text{ for some }p>1. \tag{H}\label{eq:density}
\end{equation*}
This implies that the conditional distribution of the $i$th row of $S_1$ given the other $k-1$ rows is absolutely continuous with respect to Lebesgue measure on $\Delta_k$.
Under Hypothesis (\ref{eq:density}), Crane and Lalley \cite[Corollary~4.14, Proposition~5.3 and Theorem~5.7]{CraneLalley} showed that the EFCP chain on $[k]^n$ is ergodic and mixes in $O(\log n)$ steps. Moreover, they showed that the chain exhibits the cutoff phenomenon at $\theta_{\mathrm{CL}}\log n$, where $\theta_{\mathrm{CL}}$ is the {\em cutoff constant}.

In this paper, we continue the study of the mixing time of EFCP chains. 
We refine Crane and Lalley's cutoff result by identifying its Gaussian limit profile in total variation (TV) and a $\sqrt{\log n}$ cutoff window. For a prescribed initial word, the size of its second-largest color class determines the mixing scale. Our application to the twisted Bose--Einstein chain generalizes Nestoridi--Sly's binary profile and resolves the $\ell^1$ part of Diaconis--Lin--Ram's cutoff conjecture; the precise comparisons appear below.

\subsection{Main Results}

Let $K_n$ be the transition kernel of the $n$-coordinate restriction $(X_t^{[n]})$ of the EFCP chain $(X_t)$. Let $S$ be a row-stochastic matrix distributed according to $\Sigma$ and let $S_1, S_2, \ldots$ be iid copies of $S$. 
Let $R_0 = I_k$ and let $\mathcal S_t=(S_1,\ldots,S_t)$. Averaging \eqref{conditionalproductformula} over the matrices for each starting word gives the $t$-step transition kernel
\begin{equation}
 K_n^t=\E[R_t^{\otimes n}]. \label{eq:conditional-product}
\end{equation}
In the sequel, we assume Hypothesis \eqref{eq:density} holds, and that $k$ and the law of $S$ remain fixed as $n\to\infty$.

For the EFCP chain $(X_t)$ on $[k]^\N$, define its {\em asymptotic frequency vector} to be
\[ \Psi_t=(\Psi_{t,1},\ldots,\Psi_{t,k}),\qquad \Psi_{t,b}:=\lim_{n\to\infty}\frac1n\sum_{r=1}^n\1_{\{X_t^r=b\}},\quad b\in[k]. \]
If $X_0$ is exchangeable, then these limits exist almost surely. 
Crane \cite[Theorem~1.2, (1.4)--(1.5)]{Crane}
showed that $(\Psi_t)$ is a Markov chain on $\Delta_k$, such that
\begin{equation}
\Psi_t = \Psi_{t-1}S_t = \Psi_0 R_t \label{eq:frequency-update}
\end{equation}
almost surely for all $t \ge 1$, where $(S_t)$ are the same matrices used to construct $(X_t)$. 
For fixed $t$, the coordinate-sampling fluctuations vanish as $n\to\infty$. Thus given $\Psi_0$, the limiting color proportions depend only on $S_1,\ldots,S_t$.

The frequency chain \eqref{eq:frequency-update} has a stationary law $\lambda$ \cite[Section~4.2, paragraph before Proposition~4.4]{CraneLalley}. 
Take $P\sim\lambda$. Let $Y=(Y_1,\ldots,Y_n)\in[k]^n$ be a random vector such that, given $P$, its coordinates are independently distributed 
according to $\Cat(P)$. Take $(P,Y)$ independent of the paintbox sequence. This gives the mixture of product measures in Crane--Lalley \cite[Proposition~5.1 and Remark~5.2]{CraneLalley},
\begin{equation} \pi_n:=\mathcal L(Y)=\int_{\Delta_k}p^{\otimes n}\,\lambda(dp)=\E[P^{\otimes n}],\qquad p^{\otimes n}(y)=\prod_{r=1}^n p_{y_r}. \label{eq:stationary-mixture} \end{equation}
Given $P$ and $S_1$, one update gives independent coordinates with common law $\Cat(PS_1)$. Since $PS_1\stackrel d=P$ by stationarity of $\lambda$, we have $\pi_nK_n=\E[(PS_1)^{\otimes n}]=\pi_n$. By ergodicity under \eqref{eq:density}, $\pi_n$ is the unique stationary distribution of the EFCP chain on $[k]^n$.

Observe that if one coordinate has initial distribution $v\in\Delta_k$, its conditional distribution at time $t$ given $R_t$ is $vR_t$.
Let $R_t(\Delta_k)$ be the convex hull of $\{e_1 R_t, \ldots, e_k R_t\}$, where $e_i$ is the $i$th canonical basis vector of $\R^{1 \times k}$. Then $R_t(\Delta_k)$ is the set of possible conditional color distributions at time $t$ arising over all possible initial color distributions. Under Hypothesis (\ref{eq:density}), Crane and Lalley \cite[Corollary~4.14]{CraneLalley}
showed that the {\em asymptotic collapse property} of the simplex holds,
\begin{equation} \label{asymptoticcollapse}
\lim_{t \to \infty} \diam(R_t(\Delta_k)) = \lim_{t \to \infty}  \max_{i,j} \|e_i R_t - e_j R_t\| = 0\quad\text{a.s.},
\end{equation}
where $\diam(A):=\sup_{x,y\in A}\|x-y\|$ and $\|\cdot\|$ is the Euclidean norm. Define
\[ 
V:=\{v\in\R^{1\times k}:v\1=0\}
\]
to be the subspace of $\R^{1 \times k}$ consisting of all vectors orthogonal to the all ones column vector $\1$, or equivalently, the subspace with basis $e_i - e_{i+1}$, $1 \leq i \leq k-1$.
In particular, $V$ contains all differences of points in $\Delta_k$.
Since $R_t$ is row-stochastic, $(vR_t)\1=v(R_t\1)=v\1=0$ for all $v\in V$, which implies that $V$ is invariant under right multiplication by $R_t$. The restriction $\left. R_t \right|_{V}$ therefore has operator norm
\[ 
\lVert \left. R_t \right|_{V} \rVert = \sup_{\substack{v\in V\\\lVert v\rVert=1}}\lVert vR_t\rVert = \lambda_{t,1},
\]
where $\lambda_{t,1}$ is the largest singular value of $\left. R_t \right|_{V}$. 
Under Hypothesis (\ref{eq:density}), 
Crane and Lalley \cite[Proposition~4.11, (4.7)]{CraneLalley}
proved that
\begin{equation} \label{eq:lyapunov} 
\lambda_{t,1}^{1/t} \to \lambda_1
\end{equation}
almost surely as $t \to \infty$, where $\lambda_1 \in (0,1)$ is a deterministic constant, and so the matrix products $R_t$ collapse the simplex at an exponential decay rate.  

Let $\sigma > 0$ be the constant arising in the central limit theorem for $\log \lambda_{t,1}$ (see Proposition (\ref{prop:matrix-clt})) and let $\gamma = -\log \lambda_1$, where $\lambda_1$ is the limit in (\ref{eq:lyapunov}), so that
\begin{equation} \label{eq:loglyapunov}
\frac{\log \lambda_{t,1}}{t} \to -\gamma 
\end{equation}
almost surely as $t \to \infty$. Note that $\gamma > 0$ since $\lambda_1 \in (0,1)$. We remark that $\gamma$ and $\sigma$ depend only on the fixed matrix law $\Sigma$. By Proposition~\ref{prop:matrix-clt}, $\Var(\log\lambda_{t,1})=t\sigma^2+o(t)$ as $t\to\infty$, with the error term identically zero for $k=2$.

Under hypothesis \eqref{eq:density}, our main result establishes a Gaussian total variation limit profile, with a $\sqrt{\log n}$ cutoff window, for EFCP chains.

\begin{theorem} \label{thm:profile}
Let $(X_t)$ be an EFCP chain. Let $K_n$ and $\pi_n$ be the transition kernel and stationary distribution of its $n$-coordinate restriction. Assume that Hypothesis \eqref{eq:density} holds. Then for every $u\in\R$,
\begin{equation} 
\lim_{n\to\infty} \max_{x \in [k]^n} \|K_n^{t_n(u)}(x,\cdot) - \pi_n \|_{\TV} =1-\Phi(u),                                                       \label{eq:profile} 
\end{equation}
where $\Phi$ is the cumulative distribution function of the standard normal distribution and
\begin{equation}\label{eq:center-window}
t_n(u)=\left\lfloor\frac{\log n}{2\gamma}+u\frac{\sigma}{\gamma}\sqrt{\frac{\log n}{2\gamma}}\right\rfloor. 
\end{equation}
Consequently, the family $(K_n)$ exhibits cutoff at time $m_n = \frac{\log n}{2\gamma}$, with cutoff window $w_n = \frac{\sigma}{\gamma}\sqrt{\frac{\log n}{2\gamma}}$. Moreover, for every $\varepsilon\in(0,1)$, the mixing time satisfies
\begin{equation} 
t_{\mathrm{mix},n}(\varepsilon) =m_n+\Phi^{-1}(1-\varepsilon)w_n+o(w_n).                          \label{eq:mixing-time} 
\end{equation}
\end{theorem}

We remark that Crane and Lalley \cite[Theorem~5.7, (5.7)]{CraneLalley}
already established cutoff at $\theta_{\mathrm{CL}}\log n$, where $\theta_{\mathrm{CL}}=-1/(2\log\lambda_1)=1/(2\gamma)$. Therefore, Theorem~\ref{thm:profile} extends their result by identifying the Gaussian limit profile and cutoff window. 

Our second main result shows that if the second-largest color count of a prescribed starting word tends to infinity, it determines the cutoff time and window.

\begin{theorem}\label{thm:uniform-profile}
Assume \eqref{eq:density}. For $x_n\in[k]^n$, let $r_n$ be the second-largest of the $k$ counts $i_a(x_n)=|\{j:(x_n)_j=a\}|$, including zeros. If $r_n\to\infty$, then for every $u\in\R$,
\begin{equation}
 \|K_n^{t_{r_n}(u)}(x_n,\cdot)-\pi_n\|_{\TV}\longrightarrow 1-\Phi(u),
 \label{eq:balanced-profile}
\end{equation}
where $t_{r_n}(u)$ is \eqref{eq:center-window} with $n=r_n$. If $\sup_n r_n<\infty$, then $\sup_n\|K_n^t(x_n,\cdot)-\pi_n\|_{\TV}\to0$ as $t\to\infty$.

If $1\le b_n\le\lfloor n/2\rfloor$ are integers with $\log(n/b_n)=o(\sqrt{\log n})$, then for every fixed $u\in\R$, $\|K_n^{t_n(u)}(x,\cdot)-\pi_n\|_{\TV}\to1-\Phi(u)$ uniformly over words $x\in[k]^n$ whose second-largest count is at least $b_n$.
\end{theorem}

The group $S_k$ acts 
on $[k]^n$ by relabeling colors: $(\sigma x)_r=\sigma(x_r)$ for $\sigma\in S_k$.
Let $\mathcal P_{n,\le k}$ be the partitions of $[n]$ into at most $k$ nonempty blocks, and let
\[ \Pi(x):=\bigl\{\{r:x_r=a\}:a\in[k],\ i_a(x)>0\bigr\}. \]
Thus $\Pi(x)$ is the set of coordinate blocks and determines the $S_k$-orbit of $x$. The matrix law $\Sigma$ is \emph{row-column exchangeable} if, for $S\sim\Sigma$, $S\stackrel d=PSQ$ for all permutation matrices $P,Q$ \cite[Section~6]{CraneLalley}. 
Under this condition, the projected process $\Pi(X_t^{[n]})$ is Markov \cite[proof of Lemma~6.1, last display]{CraneLalley}. Let $\overline K_n$ be its kernel and $\overline\pi_n=\pi_n\Pi^{-1}$ its stationary law. 
As a corollary, our main results also hold for the projected process.

\begin{corollary} \label{cor:partitions}
Assume \eqref{eq:density} and that $\Sigma$ is row-column exchangeable.
For every $x\in[k]^n$ and $t\ge1$,
\begin{equation} \lVert K_n^t(x,\cdot)-\pi_n\rVert_{\TV} =\lVert\overline K_n^t(\Pi(x),\cdot)-\overline\pi_n\rVert_{\TV}. \label{eq:partition-tv} \end{equation}
All conclusions of Theorems~\ref{thm:profile} and~\ref{thm:uniform-profile} hold for the projected chain, with $r_n$ equal to the second-largest block size, counted as zero for a one-block partition.
\end{corollary}

\subsection{Twisted Bose--Einstein Markov Chain}\label{sec:twisted-background}

In \cite{FengPaguyo}, the current authors established a connection between the cut-and-paste process and the twisted Bose--Einstein Markov chain. Let $n,k \geq 2$ be integers and let $\theta > 0$ be a real number. Let $S_n$ act on $[k]^n$ by permuting coordinates. This group action splits $[k]^n$ into disjoint orbits, which are indexed by the set of {\em Bose--Einstein configurations}, denoted by $\Comp_{n,k}$, which are the set of all possible configurations of $n$ unlabeled balls in $k$ labeled boxes.

For $\sigma \in S_n$, let $\ell(\sigma)$ be the number of cycles of $\sigma$. For $x \in [k]^n$, let $G_x = \{g \in S_n : gx = x\}$ be its {\em stabilizer} and for $g \in S_n$, let $X_g = \{y \in [k]^n : gy = y\}$ be its {\em fixed set}. The {\em twisted Bose-Einstein Markov chain} is a Markov chain on $[k]^n$ whose transition between states $x$ and $y$ is given by the following two substeps:
\begin{enumerate}
    \item From $x \in [k]^n$, choose $\sigma \in G_x$ with probability $\frac{\theta^{\ell(\sigma)}}{\sum_{g \in G_x} \theta^{\ell(g)}}$.
    \item Given $\sigma$, choose $y\in X_\sigma$ uniformly at random. 
\end{enumerate}
Let $K_{\BE}$ and $\pi_{\BE}$ be the transition kernel and stationary distribution, respectively, of the twisted Bose--Einstein Markov chain on $[k]^n$. It was shown in \cite[Proposition~4.2, Equations~(8)--(9)]{FengPaguyo} that
\begin{equation*}
K_{\BE}(x,y) = \prod_{a = 1}^k \frac{\prod_{b=1}^k \left( \frac{\theta}{k} \right)_{(m_{a,b}(x,y))}}{(\theta)_{(i_a(x))}} \quad \text{and} \quad \pi_{\BE}(x) = \frac{\prod_{a=1}^k (\theta)_{(i_a(x))}}{(k\theta)_{(n)}}
\end{equation*}
where $i_a(x)=|\{r\in[n]:x_r=a\}|$, $m_{a,b}(x,y)=|\{r\in[n]:x_r=a,\ y_r=b\}|$, 
and $(x)_{(m)}=x(x+1)\dotsb(x+m-1)$, with $(x)_{(0)}=1$, the {\em rising factorial}. 
This chain, lumped onto the $S_n$-orbits of coordinate permutations, is called the {\em lumped twisted Bose--Einstein Markov chain} on $\Comp_{n,k}$. Setting $\theta = 1$ recovers the {\em Bose--Einstein Markov chain}, which has been the subject of much recent work \cite{Dia05, DZ, DLRSlow, DLRSchur, NS}. For the history and previous results on the Bose-Einstein Markov chain, see \cite{FengPaguyo} and the references therein. 

The twisted Bose--Einstein Markov chain on $[k]^n$ is the $n$-coordinate restriction of a {\em symmetric Dirichlet cut-and-paste process} with matrix law $\Sigma=\xi_{\theta/k}^{\otimes k}$, so the rows of $S$ are independent with common law $\xi_{\theta/k}=\Dir(\theta/k,\ldots,\theta/k)$. Feng--Paguyo \cite[Proposition~4.2, Equation~(10)]{FengPaguyo} give $K_{\BE}=\E[S^{\otimes n}]$ and $\pi_{\BE}=\E[P^{\otimes n}]$ for $P\sim\Dir(\theta,\ldots,\theta)$, where $P^{\otimes n}(y)=\prod_bP_b^{i_b(y)}$. In either this mixture or \eqref{eq:stationary-mixture}, given the mixing vector $P$, the {\em empirical frequency} of each color $b$, which is the proportion of color $b$ coordinates among the first $n$ coordinates, converges a.s. to $P_b$ by the strong law of large numbers. Since the word laws agree for all $n$, their asymptotic frequency vectors have the same law, so $\lambda=\Dir(\theta,\ldots,\theta)$.

For fixed $k$, $\E S_{ab}=1/k$ and $\Var(S_{ab})=(k-1)/(k^2(\theta+1))$, so $S_{ab}\to1/k$ in $L^2$ as $\theta\to\infty$. For fixed $n$, the bounded product $\prod_{r=1}^n S_{x_r,y_r}$ then converges in probability to $k^{-n}$, so $K_{\BE}(x,y)\to k^{-n}$: in the limit, the next word consists of independent uniform colors.

Feng--Paguyo \cite[Remark~4.4]{FengPaguyo} also identify $K_{\BE}$ 
with Crane's symmetric Dirichlet cut-and-paste kernel \cite[Example~1.7, Equation~(1.8)]{Crane}, with Crane's parameter $\alpha=\theta$. Crane--Lalley's Dirichlet parameter is instead $\alpha=\theta/k$, with transposed matrices \cite[Example~5.8]{CraneLalley}. The same labeled kernel and stationary law also appear in Crane \cite[Section~6.4, Equations~(32)--(33)]{CranePermanental}, with $X=(1)_{r,s=1}^n$ and $\alpha_{ij}=\theta/k$. 
The stationary Dirichlet mixture is also a specialization of Le Jan--Lemaire \cite[Proposition~3(ii)]{LeJanLemaire} with $F=[k]$, $p_{ab}=1/k$ and $m_a=\theta$, so $m_ap_{ab}=\theta/k$.
For $k=2,\theta=1$, the identity $K_{\BE}=\E[S^{\otimes n}]$ also appears in Diaconis--Lin--Ram \cite[Equation~(6.2), proof of Proposition~6.3]{DLRSchur}. 

As a result of the equivalence between the twisted Bose-Einstein Markov chain and the symmetric Dirichlet cut-and-paste process, we obtain the following corollary.

\begin{corollary} \label{cor:twisted}
All conclusions of Theorems~\ref{thm:profile} and~\ref{thm:uniform-profile} hold for the twisted Bose--Einstein Markov chain. 
\end{corollary}

\noindent {\bf Remarks:}
\begin{itemize}
    \item At $\theta=1$, the ordinary Bose--Einstein update \cite[Corollary~4.3 and Section~1.2]{FengPaguyo} agrees, up to relabeling, with the Burnside update of Diaconis--Lin--Ram \cite[Section~6.2]{DLRSlow}. Their Conjecture~6.4 assumes $i_a(x_n)/n\to p_a>0$ and $i_b(x_n)/n\to p_b>0$ for some $a\ne b$. Since $r_n\ge\min\{i_a(x_n),i_b(x_n)\}$, we have $\liminf r_n/n\ge\min(p_a,p_b)>0$, hence $\log(n/r_n)=O(1)$. Taking $b_n=r_n$ for large $n$ in Theorem~\ref{thm:uniform-profile} gives the TV profile $1-\Phi(u)$ at $t_n(u)$. Since $w_n=o(m_n)$, this proves their $\ell^1$ cutoff conjecture for every fixed $k\ge2$.
    \item Nestoridi--Sly \cite[Theorem~2]{NS} established the Gaussian profile and cutoff window for $k=2$ and $\theta=1$.
    \item The iid symmetric Dirichlet rows give row-column exchangeability \cite[Section~5.1, after (5.7)]{Crane}. Corollary~\ref{cor:partitions} therefore applies to the set-partition chain. 
\end{itemize}

\subsection{Outline}
Section~2 reviews total variation distance and mixing times and states the matrix central limit theorem (CLT) used in Section~\ref{sec:ingredients}. There we apply it to the paintbox product and bound total variation from above using the Hellinger bound for conditional product laws and from below by comparing two initial color classes.
In Section~\ref{sec:profile-proof} we then combine these bounds to prove the Gaussian limit profiles and the mixing-time formula \eqref{eq:mixing-time}. 
Finally, Section~\ref{sec:applications} proves the corollaries for the projected process and the twisted Bose--Einstein chain, and computes the binary Dirichlet constants.

\subsection*{Acknowledgements} 

We thank Jason Fulman for helpful comments and suggestions, and for reading an early draft of this manuscript. 

\subsection*{AI Declaration} 

AI tools (OpenAI's Codex and Overleaf's AI assistant) were used as assistive tools for identifying potentially relevant references and checking over the proofs. All mathematical statements, proofs, citations, references, and final verification were written and reviewed by the authors, who take full responsibility for the content of the manuscript. 

\section{Preliminaries}

\subsection{Total variation distance and mixing times}

For probability measures $\mu,\nu$ on a measurable space $(\Omega,\mathcal F)$, their {\em total variation distance} is
\[ \lVert\mu-\nu\rVert_{\TV} :=\sup_{E\in\mathcal F}|\mu(E)-\nu(E)|. \]
On a finite set with all subsets measurable this equals $\frac12\sum_{z\in\Omega}|\mu(z)-\nu(z)|$. Let
\[ d_n(t):=\max_{x\in[k]^n}\lVert K_n^t(x,\cdot)-\pi_n\rVert_{\TV}
\]
be the {\em worst-case total variation distance to stationarity}. Finally, let 
\[
t_{\mathrm{mix},n}(\varepsilon):=\min\{t\in\mathbb Z_{\ge0}:d_n(t)\le\varepsilon\}, \quad 0<\varepsilon<1, 
\]
be the $\varepsilon$-{\em mixing time} of $K_n$. 
This is the first time at which the law from every starting state is within $\varepsilon$ of $\pi_n$ in total variation. 

\subsection{A central limit theorem for products of random matrices}

 Let $E$ be a real Euclidean space of dimension $d\ge1$. Let $T_1,T_2,\ldots$ be iid invertible linear maps on $E$ with law $\mu$, and put $A_n=T_n\cdots T_1$. Use $\|\cdot\|$ for the Euclidean norm and its induced operator norm. For invertible $g:E\to E$, put $N(g)=\max\{\|g\|,\|g^{-1}\|\}$. The law $\mu$ is \emph{strongly irreducible} if no nonempty finite union $F$ of proper nonzero subspaces satisfies $gF\subseteq F$ for every $g\in\operatorname{supp}\mu$.

\begin{proposition}\label{prop:cdj}
Suppose $\mu$ is strongly irreducible and $\log N(T_1)\in L^2$. Then $n^{-1}\log\|A_n\|\to\lambda_\mu$ a.s. for a deterministic $\lambda_\mu\in\R$. For some $s^2\ge0$ and every fixed unit vector $x\in E$,
\[
 \frac{\log\|A_nx\|-n\lambda_\mu}{\sqrt n}\Rightarrow N(0,s^2),\qquad
 Z_n:=\frac{\log\|A_n\|-n\lambda_\mu}{\sqrt n}\Rightarrow N(0,s^2),\qquad \E Z_n^2\longrightarrow s^2.
\]
Here $N(0,s^2)$ is the centered Gaussian law of variance $s^2$, with $N(0,0)$ the point mass at zero.
\end{proposition}

For $d\ge2$, Cuny--Dedecker--Jan \cite[display after (1), Theorem~1(ii), Sections~8.1--8.2]{CDJ} give the almost sure limit defining $\lambda_\mu$. With $p=2$, their rescaled path at time $1$ equals $(\log\|A_nx\|-n\lambda_\mu)/\sqrt n$, so their functional CLT gives the vector CLT. Section~8.1 transfers Theorem~1(ii) to $\log\|A_n\|$, giving the norm CLT and $\E Z_n^2\to s^2$. By Section~8.2, strong irreducibility and the stated moment condition suffice. Both CLTs also follow from Benoist--Quint \cite[Theorem~4.11(a)]{BQ}.

For $d=1$, $\log\|A_nx\|=\log\|A_n\|=\sum_{j=1}^n\log\|T_j\|$. The strong law and the iid CLT give the proposition with $\lambda_\mu=\E\log\|T_1\|$ and $s^2=\Var(\log\|T_1\|)$. Here $\E Z_n=0$ and $\E Z_n^2=s^2$ for every $n$.

Since $\E Z_n^2\to s^2$, $(Z_n)$ is bounded in $L^2$ and hence uniformly integrable. Together with $Z_n\Rightarrow N(0,s^2)$ this gives
\begin{equation}
 \frac{\E\log\|A_n\|-n\lambda_\mu}{\sqrt n}=\E Z_n\to0,\qquad \frac{\Var(\log\|A_n\|)}{n}=\E Z_n^2-(\E Z_n)^2\to s^2. \label{eq:matrix-moment-limits}
\end{equation}

\section{Matrix fluctuations and sampling bounds} \label{sec:ingredients}

The CLT for $\log\lambda_{t,1}$ gives the upper bound on the limit profile. The CLT for $\log\|(e_a-e_b)R_t\|$, with $a\ne b$, gives the lower bound. 

\begin{proposition} \label{prop:matrix-clt}
Under Hypothesis \eqref{eq:density}, let $\gamma=-\log\lambda_1>0$ as in \eqref{eq:loglyapunov}. There exists $\sigma>0$ such that
\begin{equation} \frac{\log \lambda_{t,1}+\gamma t} {\sigma\sqrt t} \xrightarrow{D} N(0,1)                                        \label{eq:norm-clt} \end{equation}
and, for every fixed $0 \ne v\in V$,
\begin{equation} \frac{\log\lVert vR_t\rVert-\log\lVert v\rVert +\gamma t} {\sigma\sqrt t} \xrightarrow{D} N(0,1).                \label{eq:vector-clt} 
\end{equation}
Moreover, as $t\to\infty$,
\[
\E[\log\lambda_{t,1}]=-\gamma t+o(\sqrt t),\qquad
\Var(\log\lambda_{t,1})=t\sigma^2+o(t).
\]
For $k=2$, both error terms vanish for every $t\ge1$.
\end{proposition}

\begin{proof}
Put $d:=\dim V=k-1$, define $T_j:V\to V$ by $T_jv:=vS_j$, and write $T:=T_1$ and $S:=S_1$. Then $(T_t\cdots T_1)v=vS_1\cdots S_t=vR_t$, so $\|T_t\cdots T_1\|=\lambda_{t,1}$, and \eqref{eq:loglyapunov} gives $t^{-1}\log\lambda_{t,1}\to-\gamma<0$ a.s.

We verify the hypotheses of Proposition~\ref{prop:cdj} for $E=V$ and $\mu=\mathcal L(T)$.

\emph{Density and invertibility.} Write $w\in\R^{1\times k}$ as $v+ce_k$, where $c=w\1$ and $v=w-ce_k\in V$. With $b=e_kS-e_k\in V$,
\begin{equation} (v+ce_k)S=(Tv+cb)+ce_k. \label{eq:row-block} \end{equation}
Conversely, any linear $T:V\to V$ and $b\in V$ define a unique $S$ by \eqref{eq:row-block}. Since $(wS)\1=c=w\1$ for every $w$, we have $S\1=\1$. Thus $(T,b)$ are affine coordinates on $\{S\in\R^{k\times k}: S\1=\1\}$. Extend $f$ from \eqref{eq:density} by zero outside $\Delta_k^k$ in this space. By change of variables, $(T,b)$ has a joint density $f_{T,b}$, so $T$ has density $q(A)=\int_V f_{T,b}(A,z)\,dz$. In a basis of $V$ extended by $e_k$, \eqref{eq:row-block} is block triangular with diagonal blocks $T$ and $1$, so $\det T=\det S$. Crane--Lalley \cite[proof of Proposition~4.9, last sentence, p.~12]{CraneLalley}, applied to $S^{\mathsf T}$, give finite moments of all orders for $\log|\det S^{\mathsf T}|=\log|\det S|$, in particular $\log|\det S|\in L^2$. Thus $\det T=\det S\ne0$ a.s., so $T$ is invertible a.s.

\emph{Logarithmic second moment.} Write $\|\cdot\|_F$ for the Frobenius norm. If $a_1\ge\cdots\ge a_d$ are the singular values of $T$, then $a_1=\|T\|\le\|S\|\le\|S\|_F\le\sqrt k$ and $\prod_i a_i=|\det T|=|\det S|$. Hence
\[
 \|T^{-1}\|=\frac1{a_d}=\frac{\prod_{i<d}a_i}{|\det S|}\le\frac{k^{(d-1)/2}}{|\det S|},\qquad 0\le\log N(T)\le\tfrac d2\log k+\big|\log|\det S|\big|\in L^2.
\]
For $A=T_t\cdots T_1$, $\|A\|^{-1}\le\|A^{-1}\|$ and $N(A)\le\prod_{j=1}^tN(T_j)$ give $|\log\lambda_{t,1}|\le\log N(A)\le\sum_{j=1}^t\log N(T_j)\in L^2$.

\emph{Strong irreducibility.} Suppose a nonempty finite union $F$ of proper nonzero subspaces of $V$ satisfied $gF\subseteq F$ for every $g\in\operatorname{supp}\mu$. For $0\ne v\in F$, this gives $\Pp(Tv\in F)=1$. But $A\mapsto Av$ is linear and onto $V$, so the density of $T$ gives $Tv$ a density and $\Pp(Tv\in F)=0$.

For fixed $v\in V\setminus\{0\}$, take $n=t$ and $x=v/\|v\|$ in Proposition~\ref{prop:cdj}. Then $\|A_tx\|=\|vR_t\|/\|v\|$, $\|A_t\|=\lambda_{t,1}$ and $\lambda_\mu=-\gamma$ by \eqref{eq:loglyapunov}. Thus the two centered logarithms divided by $\sqrt t$ converge in law to $N(0,\sigma^2)$ with $\sigma^2=s^2$, and \eqref{eq:matrix-moment-limits} gives the mean and variance asymptotics. For $k=2$, $T_j$ is multiplication by $\det T_j=\det S_j$. The scalar case therefore gives exact moments and
\begin{equation} (\gamma,\sigma^2)=\bigl(-\E\log|\det S|,\Var(\log|\det S|)\bigr). \label{eq:binary-determinant} \end{equation}

It remains to prove $\sigma^2>0$. In an orthonormal basis of $V$, put $r_j:=\|T_j\|_F>0$ and $H_j:=T_j/r_j$. The bounds $N(T)^{-1}\le\|T\|\le r_1\le\sqrt d\,\|T\|\le\sqrt d\,N(T)$ give $|\log r_1|\le\log N(T)+\tfrac12\log d\in L^2$. For almost every $h$ under the law of $H_1$, polar coordinates give $\Pp(r_1\in dr\mid H_1=h)\propto q(rh)r^{d^2-1}\,dr$ for $r>0$. This conditional law has no atoms, so $\Var(\log r_1\mid H_1)>0$ a.s. By homogeneity of the norm,
\begin{equation} \log\lambda_{t,1}=\sum_{j=1}^t\log r_j+\log\|H_t\cdots H_1\|. \label{eq:radius-product} \end{equation}
Given $H_1,\ldots,H_t$, $\log\|H_t\cdots H_1\|$ is fixed. Since the pairs $(r_j,H_j)$ are i.i.d., the radii $r_1,\ldots,r_t$ are conditionally independent given $H_1,\ldots,H_t$, with respective laws $\mathcal L(r_j\mid H_j)$. The law of total variance gives
\[
 \Var(\log\lambda_{t,1})\ge\E\Var(\log\lambda_{t,1}\mid H_1,\ldots,H_t)\overset{\eqref{eq:radius-product}}{=}\sum_{j=1}^t\E\Var(\log r_j\mid H_j)=t\,\E\Var(\log r_1\mid H_1).
\]
Divide by $t$ and use \eqref{eq:matrix-moment-limits} to obtain $\sigma^2\ge\E\Var(\log r_1\mid H_1)>0$. Division by $\sigma$ now gives \eqref{eq:norm-clt} and \eqref{eq:vector-clt}.
\end{proof}

\medskip

Feng--Paguyo \cite[proof of Theorem~6.9]{FengPaguyo} compare initial words differing in one coordinate in the Dirichlet chain by averaging their conditional product laws. Here the Hellinger bound for product measures gives a bound for any two starting words. The lower bound tests the empirical color distributions of two initial blocks, as in Crane--Lalley \cite[proof of Theorem~5.7]{CraneLalley}.

\begin{lemma} \label{lem:sampling}
For $t\ge1$ and $d\ge0$, put $M_t=\min_{a,b}(S_t)_{ab}$ and $F_t(d)=\E\min\{1,\lambda_{t,1}\sqrt{d/(2M_t)}\}$. For two words $x,y\in[k]^n$ differing in $d$ positions, $F_t(d)$ bounds the TV distance between their time-$t$ laws:
\begin{equation} \|K_n^t(x,\cdot)-K_n^t(y,\cdot)\|_{\TV}\le F_t(d). \label{eq:two-word-tv} \end{equation}
Let $a$ be a most frequent color of $x\in[k]^n$ and $j=n-i_a(x)$. Put $\eta_t:=\max_{c\in[k]}\|\mathcal L(e_cR_t)-\lambda\|_{\TV}$. Then $\eta_t\to0$ and
\begin{equation}
 \|K_n^t(x,\cdot)-\pi_n\|_{\TV}\le\min\{F_t(n),\,F_t(j)+\eta_t\}. \label{eq:upper}
\end{equation}
For $x\in[k]^n$, distinct colors $a,b$ with $i_a(x),i_b(x)>0$, and $s>0$,
\begin{equation} \lVert K_n^t(x,\cdot)-\pi_n\rVert_{\TV} \ge\Pp\bigl(\lVert(e_a-e_b)R_t\rVert>s\bigr)-\frac8{s^2}\left(\frac1{i_a(x)}+\frac1{i_b(x)}\right). \label{eq:lower} \end{equation}
\end{lemma}

\begin{proof}
\emph{Upper bound.} Given $\mathcal S_t$, put $p_r=e_{x_r}R_t$ and $q_r=e_{y_r}R_t$. By \eqref{conditionalproductformula}, the conditional endpoint laws are $\mu_x:=\bigotimes_r\Cat(p_r)$ and $\mu_y:=\bigotimes_r\Cat(q_r)$. By \eqref{eq:density}, $S_t$ has a density and the relative boundary of $\Delta_k^k$ has measure zero, so $M_t>0$ a.s. Each entry of $R_t=R_{t-1}S_t$ is a convex combination of entries in the corresponding column of $S_t$, so $p_r(b),q_r(b)\ge M_t$.
If $x_r=y_r$, then $p_r=q_r$. At the $d$ other coordinates, $e_{x_r}-e_{y_r}\in V$ has norm $\sqrt2$, so $\|p_r-q_r\|=\|(e_{x_r}-e_{y_r})R_t\|\le\sqrt2\,\lambda_{t,1}$. Use the Hellinger bound for product measures \cite[(20.27), (20.29)--(20.30)]{LPW} and $|\sqrt p-\sqrt q|=|p-q|/(\sqrt p+\sqrt q)$ for $p,q\ge M_t$ to obtain
\begin{equation}
 \|\mu_x-\mu_y\|_{\TV}^2\le\sum_{r,b}\bigl(\sqrt{p_r(b)}-\sqrt{q_r(b)}\bigr)^2\le\frac1{4M_t}\sum_r\|p_r-q_r\|^2\le\frac{d\,\lambda_{t,1}^2}{2M_t}. \label{eq:product-tv}
\end{equation}
By \eqref{eq:conditional-product}, convexity of TV, and $\|\mu_x-\mu_y\|_{\TV}\le1$,
\[
\begin{aligned}
 \|K_n^t(x,\cdot)-K_n^t(y,\cdot)\|_{\TV}
 &=\|\E\mu_x-\E\mu_y\|_{\TV}\le\E\|\mu_x-\mu_y\|_{\TV}\\
 &\overset{\eqref{eq:product-tv}}{\le}\E\min\!\left\{1,\lambda_{t,1}\sqrt{d/(2M_t)}\right\}=F_t(d).
\end{aligned}
\]
For $Y\sim\pi_n$, stationarity gives $\E K_n^t(Y,\cdot)=\pi_n$. By convexity of TV and monotonicity of $F_t$, since any two words differ in at most $n$ positions,
\[
 \|K_n^t(x,\cdot)-\pi_n\|_{\TV}\le\E\|K_n^t(x,\cdot)-K_n^t(Y,\cdot)\|_{\TV}\overset{\eqref{eq:two-word-tv}}{\le}F_t(n).
\]
Write $a^n=(a,\ldots,a)$. By \eqref{eq:conditional-product} and \eqref{eq:stationary-mixture}, $K_n^t(a^n,\cdot)=\E[(e_aR_t)^{\otimes n}]$ and $\pi_n=\E[P^{\otimes n}]$ for $P\sim\lambda$. TV contraction under the sampling kernel $p\mapsto p^{\otimes n}$ gives
\begin{equation}
 \|K_n^t(a^n,\cdot)-\pi_n\|_{\TV}\le\|\mathcal L(e_aR_t)-\lambda\|_{\TV}\le\eta_t. \label{eq:monochromatic-tv}
\end{equation}
Since $x$ and $a^n$ differ at $j$ positions, the triangle inequality with \eqref{eq:two-word-tv} and \eqref{eq:monochromatic-tv} gives
\[
 \|K_n^t(x,\cdot)-\pi_n\|_{\TV}\le\|K_n^t(x,\cdot)-K_n^t(a^n,\cdot)\|_{\TV}+\|K_n^t(a^n,\cdot)-\pi_n\|_{\TV}\le F_t(j)+\eta_t.
\]
For $p\in\Delta_k$, take $(v,c)=(p-e_k,1)$ in \eqref{eq:row-block}. The frequency update becomes $pS-e_k=T(p-e_k)+b$, where $Tv=vS$ on $V$ and $b=e_kS-e_k$. Proposition~\ref{prop:matrix-clt} and its proof give a joint density for $(T,b)$ and $t^{-1}\log\|T_t\cdots T_1\|\to-\gamma<0$ a.s. Also $\|T\|\le\sqrt k$ and $\|b\|\le\diam(\Delta_k)=\sqrt2$. Since $PS\stackrel d=P$, the translated recursion has stationary law $\mathcal L(P-e_k)$. For initial state $e_a-e_k$, Alsmeyer \cite[Example~2.6(d) and (3.1)]{Alsmeyer}, with $(A,B)=(T,b)$, gives $\|\mathcal L(e_aR_t-e_k)-\mathcal L(P-e_k)\|_{\TV}\to0$. Translation by $e_k$ preserves TV, so taking the maximum over the $k$ colors gives $\eta_t\to0$.

\smallskip\noindent\emph{Lower bound.} Put $n_a=i_a(x)$, $n_b=i_b(x)$ and $v=e_a-e_b$. Test the difference between the two blocks' empirical color distributions:
\[
 Z(y)=\frac1{n_a}\sum_{r:x_r=a}e_{y_r}-\frac1{n_b}\sum_{r:x_r=b}e_{y_r},\qquad E=\{y:\|Z(y)\|>s/2\}.
\]
For independent samples with laws $p,q$ in the two blocks, put $m=\E Z=p-q$. For $C\sim\Cat(p)$ and $D\sim\Cat(q)$, we have $\E\|e_C-p\|^2=1-\|p\|^2$ and $\E\|e_D-q\|^2=1-\|q\|^2$. Markov's inequality and independence of the samples give
\begin{equation}\label{eq:two-block-noise}
\begin{aligned}
 \Pp(\|Z-m\|\ge s/2)&\le\frac4{s^2}\E\|Z-m\|^2
 =\frac4{s^2}\left(\frac{\E\|e_C-p\|^2}{n_a}+\frac{\E\|e_D-q\|^2}{n_b}\right)\\
 &=\frac4{s^2}\left(\frac{1-\|p\|^2}{n_a}+\frac{1-\|q\|^2}{n_b}\right)\le\frac4{s^2}\left(\frac1{n_a}+\frac1{n_b}\right)=:\delta.
\end{aligned}
\end{equation}
On $\{\|Z-m\|<s/2\}$, the triangle inequality gives $\|m\|>s\Rightarrow E$ and $m=0\Rightarrow E^c$. Given $\mathcal S_t$, \eqref{conditionalproductformula} gives $(p,q)=(e_aR_t,e_bR_t)$, hence $m=vR_t$. For a stationary word $Y$, \eqref{eq:stationary-mixture} gives $(p,q)=(P,P)$ given $P$, hence $m=0$. Applying \eqref{eq:two-block-noise} under each conditional law gives
\begin{equation}
 \Pp(X_t^{[n]}\in E\mid X_0^{[n]}=x,\mathcal S_t)\ge\1_{\{\|vR_t\|>s\}}-\delta,\qquad \Pp(Y\in E\mid P)\le\delta. \label{eq:block-test-errors}
\end{equation}
Averaging \eqref{eq:block-test-errors} and testing $E$ gives $\|K_n^t(x,\cdot)-\pi_n\|_{\TV}\ge K_n^t(x,E)-\pi_n(E)\ge\Pp(\|vR_t\|>s)-2\delta$, proving \eqref{eq:lower}.
\end{proof}

\section{Proof of the Gaussian profile} \label{sec:profile-proof}

\begin{proof}[Proof of Theorems~\ref{thm:profile} and~\ref{thm:uniform-profile}]
For $x\in[k]^n$, choose two most frequent colors $a,c$ with $i_a(x)\ge i_c(x)=r$, and put $v=e_a-e_c$. To obtain the profile, we squeeze the distance between a vector tail and a norm tail. The thresholds $t$ and $1/t$ make the sampling errors vanish while shifting the log thresholds by only $\log t=o(\sqrt t)$. For $t\ge1$, we claim
\begin{equation}
 \Pp(\sqrt r\,\|vR_t\|>t)-16/t^2\le\|K_n^t(x,\cdot)-\pi_n\|_{\TV}\le\Pp(\sqrt r\,\lambda_{t,1}>1/t)+\delta_t, \label{eq:sampling-squeeze}
\end{equation}
where $\delta_t$ depends only on $t$ and the fixed matrix law and tends to zero as $t\to\infty$. For the lower bound, take $s=t/\sqrt r$ in \eqref{eq:lower} when $r>0$. Since $i_a(x)\ge i_c(x)=r$, the error is at most $16/t^2$. For $r=0$ the left side is nonpositive.

For the upper bound, $j=\sum_{h\ne a}i_h(x)\le(k-1)r$ in \eqref{eq:upper}. On $\{\sqrt r\,\lambda_{t,1}\le1/t\}$ the integrand in $F_t(j)$ is at most $\min\{1,t^{-1}\sqrt{(k-1)/(2M_t)}\}$, and elsewhere it is at most $1$. Since $M_t\stackrel d=M_1$ and $M_1>0$ a.s., we obtain \eqref{eq:sampling-squeeze} with $\delta_t=\eta_t+\E\min\{1,t^{-1}\sqrt{(k-1)/(2M_1)}\}\to0$ by dominated convergence and Lemma~\ref{lem:sampling}. In particular, if $r_n\le N$ for all $n$ and some fixed $N$, then $t\sqrt N\,\lambda_{t,1}\to0$ a.s. by \eqref{eq:loglyapunov}, so \eqref{eq:sampling-squeeze} gives $\sup_n\|K_n^t(x_n,\cdot)-\pi_n\|_{\TV}\le\Pp(t\sqrt N\,\lambda_{t,1}>1)+\delta_t\to0$.

For $1\le b\le r\le N$, using $\sqrt b$ in place of $\sqrt r$ shrinks the lower event in \eqref{eq:sampling-squeeze}, and using $\sqrt N$ enlarges the upper event. Fix $u\in\R$, let $N\to\infty$ with $b=b_N$ satisfying $\log(N/b)=o(\sqrt{\log N})$, and take $t=t_N(u)$. By \eqref{eq:center-window}, $t\sim m_N$ and $z_N:=(\gamma t-\tfrac12\log N)/(\sigma\sqrt t)=u\sqrt{m_N/t}+O(t^{-1/2})\to u$. Since $\|v\|=\sqrt2$, the standardized thresholds in the vector and norm CLTs are, respectively,
\[
 \frac{\gamma t+\log(t/\sqrt{2b})}{\sigma\sqrt t}
 =z_N+\frac{\log(t/\sqrt2)+\tfrac12\log(N/b)}{\sigma\sqrt t}\to u,\qquad
 \frac{\gamma t-\log(t\sqrt N)}{\sigma\sqrt t}=z_N-\frac{\log t}{\sigma\sqrt t}\to u.
\]
By \eqref{eq:vector-clt}, \eqref{eq:norm-clt}, and continuity of $\Phi$, taking the minimum over the $k(k-1)$ ordered color pairs gives
\begin{equation}
 \min_{a\ne c}\Pp\bigl(\sqrt b\,\|(e_a-e_c)R_t\|>t\bigr)\to1-\Phi(u),\qquad \Pp(\sqrt N\,\lambda_{t,1}>1/t)\to1-\Phi(u). \label{eq:profile-tail-limits}
\end{equation}
Since $16/t^2\to0$ and $\delta_t\to0$, these limits and \eqref{eq:sampling-squeeze} give
\[
 \|K_n^{t_N(u)}(x,\cdot)-\pi_n\|_{\TV}\longrightarrow1-\Phi(u)
 \qquad\text{uniformly over }n\text{ and }x\in[k]^n\text{ with }b\le r\le N.
\]

Take $(N,b)=(r_n,r_n)$ for \eqref{eq:balanced-profile} when $r_n\to\infty$, and $(N,b)=(n,b_n)$ for convergence uniformly over words with $r\ge b_n$. Since $r\le n$ for every word, \eqref{eq:sampling-squeeze} gives $d_n(t)\le\Pp(\sqrt n\,\lambda_{t,1}>1/t)+\delta_t$. Taking $N=n$ and $t=t_n(u)$ in \eqref{eq:profile-tail-limits} gives $\limsup_{n\to\infty}d_n(t_n(u))\le1-\Phi(u)$. For $x_n=(1^{\lfloor n/2\rfloor},2^{\lceil n/2\rceil})$, take $N=n$ and $b=r=\lfloor n/2\rfloor$. Since $\log(N/b)\to\log 2$, the uniform limit above gives
\[
 \liminf_{n\to\infty}d_n(t_n(u))\ge\lim_{n\to\infty}\|K_n^{t_n(u)}(x_n,\cdot)-\pi_n\|_{\TV}=1-\Phi(u).
\]
Together these bounds give \eqref{eq:profile}. Since $w_n/m_n=\sigma/(\gamma\sqrt{m_n})\to0$ by \eqref{eq:center-window} and $1-\Phi(u)$ tends to $1$ and $0$ as $u\to-\infty$ and $u\to+\infty$, respectively, \eqref{eq:profile} gives cutoff at $m_n$ with window $w_n$.

Let $\varepsilon_n\in(0,1)$ tend to $\varepsilon\in(0,1)$ and put $z=\Phi^{-1}(1-\varepsilon)$. The mixing time is integer-valued, and stationarity and TV contraction make $d_n(t)$ nonincreasing. Thus, by the definition of $t_{\mathrm{mix},n}$, for fixed $v\ne z$ we eventually have
\[
 \frac{t_{\mathrm{mix},n}(\varepsilon_n)-m_n}{w_n}\le v
 \overset{\eqref{eq:center-window}}{\iff} t_{\mathrm{mix},n}(\varepsilon_n)\le t_n(v)
 \iff d_n(t_n(v))\le \varepsilon_n
 \overset{\eqref{eq:profile}}{\iff} v>z.
\]
The last equivalence uses $\varepsilon_n\to1-\Phi(z)$ and the strict decrease of $1-\Phi$. Taking $v$ on either side of $z$ gives $(t_{\mathrm{mix},n}(\varepsilon_n)-m_n)/w_n\to z$. The constant choice $\varepsilon_n=\varepsilon$ gives \eqref{eq:mixing-time}.
\end{proof}

\begin{remark} \label{rem:varying-accuracy}
For every fixed \(0<a<1/2\), the mixing-time formula \(\eqref{eq:mixing-time}\) holds uniformly for \(\varepsilon\in[a,1-a]\):
\[
\sup_{\varepsilon\in[a,1-a]}
\left|
\frac{t_{\mathrm{mix},n}(\varepsilon)-m_n}{w_n}
-\Phi^{-1}(1-\varepsilon)
\right|\longrightarrow0.
\]
Otherwise the displayed difference in absolute value is at least $\delta>0$ along some $n_j\to\infty$ and $\varepsilon_j\in[a,1-a]$. By compactness, pass to a subsequence with $\varepsilon_j\to\varepsilon\in[a,1-a]$. The preceding proof with accuracies $\varepsilon_j$ and the continuity of $\Phi^{-1}$ give the same limit $\Phi^{-1}(1-\varepsilon)$ for both terms, a contradiction.
\end{remark}

\begin{remark} \label{rem:weaker-density}
By the determinant-moment bound in Proposition~\ref{prop:matrix-clt}, \eqref{eq:density} implies the following hypothesis, under which Theorems~\ref{thm:profile} and~\ref{thm:uniform-profile} remain valid:
\begin{equation*} S\text{ has a joint density on }\Delta_k^k,\qquad \E\bigl|\log|\det S|\bigr|^2<\infty. \tag{H$'$}\label{eq:weaker-density} \end{equation*}
Under \eqref{eq:weaker-density}, the density and inverse-norm estimates in the proof of Proposition~\ref{prop:matrix-clt} verify the hypotheses of Proposition~\ref{prop:cdj}, so $t^{-1}\log\lambda_{t,1}\to-\gamma\in\R$ a.s. Joint density gives $\Pp(M_1\ge\varepsilon)>0$ for some $\varepsilon>0$, so Crane--Lalley \cite[Remark~4.16]{CraneLalley}, with $Q_t=R_t^{\mathsf T}$, give exponential decay of $\|(e_i-e_k)R_t\|$ for every $i<k$, hence $\gamma>0$ because the $e_i-e_k$ span $V$.
\end{remark}

\section{Set partitions and twisted chains} \label{sec:applications}

\begin{proof}[Proof of Corollary~\ref{cor:partitions}]
Crane--Lalley \cite[proof of Lemma~6.1, first display, p.~22]{CraneLalley}, with paintbox $S^{\mathsf T}$, give $K_n(\sigma x,\tau y)=K_n(x,y)$ for $\sigma,\tau\in S_k$. Taking $\tau=\sigma$ gives equivariance. Taking $\sigma=\mathrm{id}$ gives $K_n(x,\tau y)=K_n(x,y)$. By stationarity, $\pi_n(\tau y)=\sum_x\pi_n(x)K_n(x,\tau y)=\pi_n(y)$. Feng \cite[Theorem~3.26]{FengDual}, with $(G,S,P)=(S_k,[k]^n,K_n)$ and orbit map $\Pi$, now gives \eqref{eq:partition-tv}.

Since $\Pi$ is onto, $\max_{\xi\in\mathcal P_{n,\le k}}\lVert\overline K_n^t(\xi,\cdot)-\overline\pi_n\rVert_{\TV}\overset{\eqref{eq:partition-tv}}{=}d_n(t)$ for $t\ge1$. This transfers the worst-case profile and the mixing-time formula \eqref{eq:mixing-time} since $t_n(u)\to\infty$ for each fixed $u$. The block sizes of $\Pi(x)$ are the positive color counts of $x$, so \eqref{eq:partition-tv} also transfers the prescribed-start conclusions uniformly.
\end{proof}

Under \eqref{eq:density}, Corollary~\ref{cor:partitions} sharpens Crane--Lalley's leading-order cutoff time \cite[Corollary~6.4]{CraneLalley} to a Gaussian profile. For row-column exchangeable laws, Remark~\ref{rem:weaker-density} gives the same transfer under \eqref{eq:weaker-density}.

For the rest of this section fix $\theta>0$. Write $(\gamma_{k,\theta},\sigma_{k,\theta})$ for the constants of the Dirichlet matrix law $\Sigma=\xi_{\theta/k}^{\otimes k}$.

\begin{proof}[Proof of Corollary~\ref{cor:twisted}]
By Section~\ref{sec:twisted-background}, it remains to check \eqref{eq:density} for the Dirichlet paintbox. Feng--Paguyo \cite[Section~1.2, p.~4]{FengPaguyo}, after transposition, give $g\in L^p(\Delta_k)$ for the common $\Dir(\theta/k,\ldots,\theta/k)$ row density $g$ and some $p>1$. Row independence gives $\int_{\Delta_k^k} f^p=(\int_{\Delta_k}g^p)^k<\infty$.
\end{proof}

\begin{remark} \label{rem:monochromatic}
For fixed $k,\theta$ and $0<\varepsilon<1$, the worst-case mixing time is $\Theta(\log n)$ by Theorem~\ref{thm:profile}. From a monochromatic word $a^n$ it is $O(1)$ by Theorem~\ref{thm:uniform-profile} with $r_n=0$. Here $\nu:=\mathcal L(e_aS_1)=\xi_{\theta/k}$ and $\lambda=\Dir(\theta,\ldots,\theta)$. By TV contraction and \eqref{eq:monochromatic-tv} at $t=1$,
\[
 \|K_n^t(a^n,\cdot)-\pi_n\|_{\TV}\le\|K_n(a^n,\cdot)-\pi_n\|_{\TV}\le\|\nu-\lambda\|_{\TV}<1\qquad(t\ge1),
\]
since the two Dirichlet densities have positive overlap on the simplex interior. For $k=2$ and $\theta\ge1$, Diaconis--Zhong \cite[Theorem~4, Equation~(5.8)]{DZ} give, from the all-ones word and hence by relabeling from either monochromatic word,
\[ \|K_n^t(a^n,\cdot)-\pi_n\|_{\TV}\asymp_\theta [2(1+\theta)]^{-t},\qquad n\ge2,\quad t\ge1. \]
\end{remark}

For the binary Dirichlet chain, put $U_j=(S_j)_{11}$ and $V_j=(S_j)_{21}$. The two rows are independent, so $U_j,V_j\overset{\mathrm{iid}}{\sim}\Beta(\theta/2,\theta/2)$.

\begin{remark} \label{rem:binary-frequency}
Since $k=2$, $\Psi_t=(\Psi_{t,1},1-\Psi_{t,1})$, so \eqref{eq:frequency-update} reduces to
\[ \Psi_{t+1,1}=\Psi_{t,1}U_{t+1}+(1-\Psi_{t,1})V_{t+1}. \]
With $(x,Z,Z')=(\Psi_{t,1},U_{t+1},V_{t+1})$, this is Diaconis--Zhong's discrete-time chain on $[0,1]$ \cite[Section~6, paragraph preceding Theorem~5]{DZ}. By their Theorem~5 the chain has stationary law $\Beta(\theta,\theta)$ and Jacobi eigenfunctions. Under $z=2x-1$ the beta weight is proportional to $(1-z^2)^{\theta-1}$, giving the degree-$m$ eigenfunction $P_m^{(\theta-1,\theta-1)}(2x-1)$ for $m\ge0$.
\end{remark}

Let $\Gamma$ be the gamma function, and write $\psi=\Gamma'/\Gamma$ and $\psi_1=\psi'$ for the digamma and trigamma functions, respectively.

\begin{lemma} \label{lem:binary-constants}
For $k=2$,
\begin{align} \gamma_{2,\theta} &=\frac32\psi(\theta)-\psi\left(\frac\theta2\right) -\frac12\psi(1),                                                \label{eq:binary-gamma}\\ \sigma_{2,\theta}^2 &=\frac12\psi_1\left(\frac\theta2\right) +\frac34\psi_1(1)-\frac54\psi_1(\theta).                      \label{eq:binary-sigma} \end{align}
\end{lemma}

\begin{proof}
Since $\det S_1=U_1(1-V_1)-V_1(1-U_1)=U_1-V_1$, \eqref{eq:binary-determinant} gives
\begin{equation} (\gamma_{2,\theta},\sigma_{2,\theta}^2)=(-\E L,\Var L),\qquad L=\log|U_1-V_1|. \label{eq:binary-log-moments} \end{equation}

Janson \cite[Example~B.14, (B.57)--(B.58)]{Janson} evaluates $\E|X_1-X_2|^{2z}$ for independent $\Beta(\alpha,\beta)$ variables. Substituting $(X_1,X_2)=(U_1,V_1)$ and $(\alpha,\beta,z)=(\theta/2,\theta/2,s/2)$ gives, for $\operatorname{Re}s>-\min\{1,\theta\}$,
\begin{equation} \E e^{sL} =\frac{\Gamma(\theta)^2 \Gamma\!\left(\frac{\theta+s}{2}\right)^2\Gamma(1+s)} {\Gamma(\theta/2)^2\Gamma(\theta+s/2) \Gamma(\theta+s)\Gamma(1+s/2)}. \label{eq:binary-mgf} \end{equation}
Since \eqref{eq:binary-mgf} is finite near zero, $\ell(s)=\log\E e^{sL}$ satisfies $\ell'(0)=\E L$ and $\ell''(0)=\Var L$. By \eqref{eq:binary-log-moments}, differentiating the logarithm of \eqref{eq:binary-mgf} gives \eqref{eq:binary-gamma}--\eqref{eq:binary-sigma}, since
\begin{align*}
 -\gamma_{2,\theta}=\ell'(0)&=\psi(\theta/2)+(1-\tfrac12)\psi(1)-(1+\tfrac12)\psi(\theta),\\
 \sigma_{2,\theta}^2=\ell''(0)&=\tfrac12\psi_1(\theta/2)+(1-\tfrac14)\psi_1(1)-(1+\tfrac14)\psi_1(\theta).\qedhere
\end{align*}
\end{proof}

\begin{corollary} \label{cor:NS}
For $k=2$ and $\theta=1$, $\gamma_{2,1}=2\log2$ and $\sigma_{2,1}^2=\pi^2/6$. The worst-case profile \eqref{eq:profile} has cutoff time and window
\[ m_n=\frac{\log n}{\log16}, \qquad w_n=\frac{\pi}{4\sqrt6\,(\log2)^{3/2}}\sqrt{\log n}. \]
\end{corollary}

\begin{proof}
Set $\theta=1$ in Lemma~\ref{lem:binary-constants}. 
Using the special values of the digamma and trigamma functions,
\[
 \gamma_{2,1}=\psi(1)-\psi(1/2)=2\log2,\qquad \sigma_{2,1}^2=\tfrac12\bigl(\psi_1(1/2)-\psi_1(1)\bigr)=\tfrac12\left(\frac{\pi^2}{2}-\frac{\pi^2}{6}\right)=\frac{\pi^2}{6}.
\]
Substituting these constants in \eqref{eq:center-window} gives the stated cutoff time and window for the profile in Corollary~\ref{cor:twisted}.
\end{proof}

Relabeling colors $1,2$ as $0,1$ gives the binary Burnside update \cite[p.~2]{NS} and preserves total variation, so Corollary~\ref{cor:NS} recovers Nestoridi--Sly's Theorem~2.


\begin{thebibliography}{99}

\bibitem{BQ}
Y.~Benoist and J.-F.~Quint, \href{https://doi.org/10.1214/15-AOP1002}{\emph{Central limit theorem for linear groups}}, Annals of Probability \textbf{44} (2016), no.~2, 1308--1340.

\bibitem{CDJ}
C.~Cuny, J.~Dedecker, and C.~Jan, \href{https://doi.org/10.1214/16-AIHP773}{\emph{Limit theorems for the left random walk on $\GL_d(\R)$}}, Ann. Inst. Henri Poincar\'e Probab. Stat. \textbf{53} (2017), no.~4, 1839--1865.

\bibitem{Crane}
H.~Crane, \href{https://doi.org/10.1214/14-AOP922}{\emph{The cut-and-paste process}}, Annals of Probability \textbf{42} (2014), no.~5, 1952--1979.

\bibitem{CraneLalley}
H.~Crane and S.~P.~Lalley, \href{https://doi.org/10.1214/EJP.v18-2389}{\emph{Convergence rates of Markov chains on spaces of partitions}}, Electronic Journal of Probability \textbf{18} (2013), no.~61, 1--23.

\bibitem{Dia05}
P.~Diaconis, 
\href{https://www.sciencedirect.com/science/article/pii/S0246020305000142}{\emph{Analysis of a Bose--Einstein Markov chain}},
Annales de l'Institut Henri Poincar\'{e}, Probabilit\'{e}s et Statistiques, 41 (3) (2005), 409-418. 

\bibitem{DLRSlow}
P.~Diaconis, A.~Lin, and A.~Ram, \href{https://arxiv.org/abs/2511.01245v3}{\emph{A curiously slowly mixing Markov chain}}, arXiv:2511.01245v3 (2026).

\bibitem{DLRSchur}
P.~Diaconis, A.~Lin, and A.~Ram, \href{https://arxiv.org/abs/2512.23285v2}{\emph{Schur--Weyl duality for diagonalizing a Markov chain on the hypercube}}, arXiv:2512.23285v2 (2026).

\bibitem{DZ}
P.~Diaconis and C.~Zhong, \href{https://doi.org/10.1007/s11139-021-00482-z}{\emph{Hahn polynomials and the Burnside process}}, Ramanujan Journal \textbf{61} (2023), no.~2, 567--595.

\bibitem{FengDual}
I.~Z.~Feng, \href{https://doi.org/10.1007/s10959-026-01539-9}{\emph{The dual Burnside process}}, Journal of Theoretical Probability \textbf{39} (2026), article~78.

\bibitem{FengPaguyo}
I.~Z.~Feng and J.~E.~Paguyo, \emph{Analysis of a twisted Bose--Einstein Markov chain with applications to sampling Catalan structures}, \href{https://arxiv.org/abs/2605.16244v3}{arXiv:2605.16244v3} (2026).

\bibitem{Janson}
S.~Janson, \emph{Further examples with moments of Gamma type}, \href{https://arxiv.org/abs/1204.5637v2}{arXiv:1204.5637v2} (2013).

\bibitem{LPW}
D.~A.~Levin and Y.~Peres, with contributions by E.~L.~Wilmer, \href{https://pages.uoregon.edu/dlevin/MARKOV/markovmixing.pdf}{\emph{Markov Chains and Mixing Times}}, second edition, American Mathematical Society, 2017.

\bibitem{NS}
E.~Nestoridi and A.~Sly, \href{https://evitanestoridi.github.io/burnside.pdf}{\emph{Cutoff for the Burnside process on the hypercube}}, preprint (2026).

\bibitem{LeJanLemaire}
Y.~Le Jan and S.~Lemaire, 
\href{https://link.springer.com/article/10.1007/s00440-004-0358-7}{\emph{Products of Beta matrices and sticky flows}}, 
Probability Theory and Related Fields \textbf{130} (2004), no.~1, 109--134, \href{https://arxiv.org/abs/math/0307106v3}{arXiv version~3}.

\bibitem{CranePermanental}
H.~Crane, \href{https://doi.org/10.1007/s10955-013-0855-0}{\emph{Permanental partition models and Markovian Gibbs structures}}, Journal of Statistical Physics \textbf{153} (2013), no.~4, 698--726.

\bibitem{Alsmeyer}
G.~Alsmeyer, \href{https://doi.org/10.1023/A:1022290807360}{\emph{On the Harris recurrence of iterated random Lipschitz functions and related convergence rate results}}, Journal of Theoretical Probability \textbf{16} (2003), 217--247. \href{https://www.uni-muenster.de/Stochastik/alsmeyer/Publikationen/ifsharris.pdf}{Corrected version}.

\end{thebibliography}
\end{document}